\documentclass[11pt]{amsart}
\usepackage{hyperref}
\usepackage{mathtools}
\usepackage{amssymb}
\usepackage{color}
\usepackage{physics}
\usepackage[margin=3cm]{geometry}
\usepackage{enumitem}

\newtheorem{theorem}{Theorem}

\newtheorem{lemma}{Lemma}
\newtheorem{proposition}{Proposition}
\theoremstyle{remark}
\newtheorem{remark}{Remark}

\newcommand\eps{\varepsilon}
\newcommand\N{\mathbb{N}}
\newcommand\R{\mathbb{R}}
\newcommand\Z{\mathbb{Z}}

\newcommand\ud{\,\textnormal{d}}

\newcommand\qqq{q}
\newcommand\zs{\Z_\star}
\newcommand\zperp{\Z_\perp}

\DeclareMathOperator{\DIST}{dist}

\title[Breathers of the $\phi^4$ equation]
{Asymptotic analysis of breathers of the $\phi^4$ equation near the constant solution}

\author{Micha{\l} Kowalczyk}
\address{Departamento de Ingeniería Matemática and Centro
de Modelamiento Matemático (UMI 2807 CNRS), Universidad de Chile, Casilla
170 Correo 3, Santiago, Chile.}
\email{kowalczy@dim.uchile.cl}

\author{Yvan Martel}
\address{Laboratoire de mathématiques de Versailles, UVSQ, Université Paris-Saclay, CNRS,
Institut Universitaire de France,
45 avenue des Etats-Unis, 78035 Versailles}
\email{yvan.martel@uvsq.fr}


\thanks{M.K. was partially funded by Chilean research grants FONDECYT 1250156
and ANID FB 210005.
Part of this work was done when M.K. was visiting LMV, UVSQ, France
and IHES, France. His visit was supported by the Chilean research grant FONDECYT 1250156 and IHES}

\begin{document}

\begin{abstract}
In the small-energy limit, we study the asymptotic behavior of sequences of breathers of the nonlinear Klein-Gordon model
\[
\partial_t^2 \eta = \partial_x^2 \eta - 2 \eta + a \eta^2 + b \eta^3, \quad (t,x)\in \R\times\R,
\]
depending on the constants $a$ and $b$.
This applies to breathers close to the constant solution $\phi=1$
of the classical $\phi^4$ model, which corresponds to the case $a=-3$ and $b=-1$.
\end{abstract}

\maketitle

\section{Main result}
A classical question raised in \cite{sk} concerns the existence of breathers, \emph{i.e.} time-periodic solutions, of 
the $\phi^4$ model
\begin{equation*}
\partial_t^2\phi = \partial_x^2 \phi + \phi - \phi^3, \quad (t,x)\in \R\times\R,
\end{equation*}
close to the constant solution $\phi\equiv 1$.
Setting $\phi=1+\eta$, this is equivalent to studying small-energy, time-periodic solutions of the nonlinear model
\begin{equation*}
\partial_t^2 \eta = \partial_x^2 \eta - 2 \eta - 3 \eta^2 - \eta^3, \quad (t,x)\in \R\times\R.
\end{equation*}
In this article, we consider this question for the more general nonlinear Klein-Gordon equation
\begin{equation}\label{eq:et}
\partial_t^2 \eta = \partial_x^2 \eta - 2 \eta + a \eta^2 + b \eta^3, \quad (t,x)\in \R\times\R,
\end{equation}
where $a$ and $b$ are constants. This will allow a discussion on the parameters $a$ and $b$.
Note that for equation \eqref{eq:et}, the energy $E(\eta,\partial_t \eta)$ is conserved, where
\begin{equation}\label{eq:en}
E(\eta,\partial_t \eta) = \int \left(\frac 12 (\partial_t \eta)^2 + \frac 12 (\partial_x \eta)^2 
+ \eta^2 - \frac a3 \eta^3 - \frac b4 \eta^4\right).
\end{equation}
From this conservation law, it follows that any small initial data in $H^1 \times L^2$ leads to a global and uniformly small solution of \eqref{eq:et}.

\medskip

We refer to \cite{ggsz} for a recent advance on the non existence problem.
Our approach, initiated in the previous article \cite{KM26}, is to study the small-energy limit of a supposedly existing sequence of periodic solutions, instead of addressing directly the existence question.
The main novelty of the present article compared to \cite{KM26} is to treat the case of a nonlocalized potential in front of the quadratic term (when $a\neq 0$), which improves the range of applicability of the results.

\medbreak

We set
\begin{equation}\label{eq:si}
\sigma = \frac{5a^5+9b}{12}
\end{equation}
and we call the model focusing if $\sigma>0$ and defocusing if $\sigma\leq 0$.
In particular, if $\sigma>0$, we denote by $Q$ the unique positive even solution of 
\begin{equation}\label{eq:Qs}
Q''- Q + \sigma Q^3=0,\quad Q(y)=\frac{\sqrt{2\sigma^{-1}}}{\cosh(y)},
\end{equation}
called canonical soliton associated to \eqref{eq:et}. 
In contrast, when $\sigma\leq 0$, there exists no such solution of \eqref{eq:Qs}, which will imply a qualitative difference between the focusing and the defocusing cases.

\medbreak

\noindent We formulate assumptions on a sequence $(\eta_k)_{k\geq0}$ of global solutions of~\eqref{eq:et} in $H^1\times L^2$.
\begin{enumerate}
\item[\textnormal{(H1)}]\emph{Periodicity.}
Each solution $\eta_k$ is $T_k$-periodic with $\sup_{k\geq 0} T_k<+\infty$.
\item[\textnormal{(H2)}]\emph{Small energy.}
The sequence $(\alpha_k)_k$ defined by 
\[
\alpha_k = \|\eta_k(0)\|_{H^1(\R)}^2\quad \mbox{satisfies}\quad \lim_{k\to +\infty} \alpha_k=0.
\]
\item[\textnormal{(H3)}]\emph{Amplitude-energy ratio.}
\[
\limsup_{k\to +\infty} \alpha_k^{-1}\|\eta_k\|_{L^\infty(\R\times\R)}>0.
\]
\end{enumerate}

\noindent We prove the following asymptotic results, distinguishing the focusing and defocusing cases.

\begin{theorem}[Focusing case]\label{thm:1}
Suppose $\sigma>0$.
Assume that there exists a sequence $(\eta_k)_{k}$ of 
solutions of~\eqref{eq:et} in $\mathcal C(\R, H^1(\R)) \cap \mathcal C^1(\R, L^2(\R))$
satisfying assumptions {\rm (H1)}, {\rm (H2)} and {\rm (H3)}.
Then, up to the extraction of a subsequence, still denoted by $(\eta_k)_k$, the following hold.
\begin{enumerate}[label=\textnormal{(\roman*)}]
\item\emph{Asymptotic behavior of the period.}\label{th:i}
There exist a positive integer $n_\star$ and a positive real $\lambda>0$ 
such that, as $k\to +\infty$,
\[
\frac{T_k}{\pi n_\star} = \sqrt{2} \left(1 +\frac\lambda 4 \alpha_k^2 + o(\alpha_k^2)\right).
\]
\item\emph{Decomposition into a sum of sine-Gordon breathers.}\label{th:ii}
Let
\[
\omega_k= \frac{\sqrt{2}\pi n_\star}{T_k}\quad\mbox{and}\quad
\eps_k=\sqrt{1-\omega_k^2}.
\]
There exists an integer $J\geq 1$ and for all $j\in \{1,\ldots, J\}$,
there exist $\theta_j\in [0,2\pi)$ and a sequence of
reals $(r_{j,k})_k$ such that
\[
\lim_{k\to+\infty} \eps_k^{-1} 
\sup_{t\in \R} \int 
\biggl|\eta_k(t,x)-\eps_k \sum_{j=1}^J 
Q(\eps_k x -r_{j,k}) \cos(\omega_k t - \theta_j)\biggr|^2 \ud x =0.
\]
Moreover, if $J\geq 2$, for any $i,j\in \{1,\ldots,J\}$, $i\neq j$,
$\lim_{k\to +\infty} |r_{i,k}-r_{j,k}|=+\infty$.
\end{enumerate}
\end{theorem}

\begin{theorem}[Defocusing case]\label{thm:2}
Suppose $\sigma \leq 0$.
Assume that there exists a sequence $(\eta_k)_{k}$ of 
solutions of~\eqref{eq:et} in $\mathcal C(\R, H^1(\R)) \cap \mathcal C^1(\R, L^2(\R))$
satisfying assumptions {\rm (H1)} and {\rm (H2)}.
Then
\[
\lim_{k\to +\infty} \alpha_k^{-1}\|\eta_k\|_{L^\infty(\R\times\R)}=0.
\]
\end{theorem}

\begin{remark}
The building blocks of the asymptotic behavior described in (ii) of Theorem \ref{thm:1} correspond to the small-energy limit of the sine-Gordon breathers (see \cite[Remark 1]{KM26}), up to a multiplicative constant depending on $a$ and $b$.

Since $\varepsilon_k \sim \sqrt{\lambda} \alpha_k$, we have
\[
\frac{T_k}{\pi n_\star} - \sqrt{2} \sim \frac{\sqrt{2}}{4} \varepsilon_k^2,
\]
which means that the asymptotic behavior of the period is related to the size of the dominant solitons.
Note that $\eta_k$ may contain other smaller breather-like components in its asymptotic behavior as $k\to+\infty$.
In the defocusing case, since there exists no canonical soliton, the existence question may be more accessible,
and we see Theorem \ref{thm:2} as a first step in that direction.
\end{remark}

\begin{remark}
We have opted to work with what we see as the simplest relevant model including a resonance, but as in \cite{KM26}, it is possible to state a more general result.
In the equation \eqref{eq:et}, the constants $a$ and $b$ can be replaced by smooth potentials with converge sufficiently fast to finite limits $a$ and $b$ at $\pm\infty$. Moreover, the result remains true if we add a nonlinear perturbation
of quartic order to the model.

Compared to the main result in \cite{KM26}, we can now treat non-localized potentials for the quadratic term.
Note that such a potential modifies the equation of the canonical soliton (see \eqref{eq:si}-\eqref{eq:Qs}),
without radically changing the asymptotic analysis.
The overall strategy of the proof is close to the one in \cite{KM26} but
several refinements are needed, mainly in Lemma \ref{le:im} and Lemma~\ref{le:ww}.

Such an improvement allows us to treat the $\phi^4$ case near in the constant solution $\phi\equiv 1$, which corresponds to $a=-3$ and $b=-1$, so that $\sigma=3>0$.
This corresponds to the focusing case, which is consistent with the discussion in \cite{sk}. 
This is bringing us closer to being able to address several nonlinear models presented as a motivation in 
\cite[Remarks 4-8]{KM26}.
\end{remark}

We see our results, in a way, as complementary to the ones in \cite{ggsz} showing the non existence of small breathers for a class of cubic nonlinear Klein-Gordon equationa, under a single
bump assumption (analogous to $J=1$ in our notation), and a genericity assumption on the nonlinearity. 

There is a vast literature about the breathers of one-dimensional nonlinear Klein-Gordon equations and we refer to the recent monograph \cite{am-book} and the references 
therein for more information on the subject.  

\section{Rescaled variables and Fourier decomposition}
Let $(\eta_k)_k$ be a sequence of solutions of \eqref{eq:et} such that assumptions (H1)-(H2)-(H3) hold.
We introduce rescaled time-space variables $(s,y)$ setting
\[
v_k(s,y)= \frac 1{\alpha_k} \eta_k\left(\frac{T_k}{2\pi} s, \frac{y}{\alpha_k}\right).
\]
From \eqref{eq:et}, $v_k(s,y)$ satisfies the rescaled equation
\begin{equation}\label{eq:vv}
\frac 1{\alpha_k^2} \frac{4\pi^2}{T_k^2}\partial_s^2 v_k - \partial_y^2 v_k
+\frac2{\alpha_k^2} v_k = \qqq_k 
\end{equation}
where
\[
\qqq_k =\frac{a}{\alpha_k} v_k^2+ b v_k^3.
\]
Moreover, each function $v_k$ is $2\pi$-periodic in time.
It is thus natural to decompose it in Fourier series.
Generally, for $n\in \Z$ and a function $f$, we set
\[
C_n(f) = \frac1{2\pi}\int_0^{2\pi} f(s) e^{-ins} \ud s
\]
For $v_k$, which is a real-valued function, we set, for $n\geq 0$,
\[
v_k(s,y) = \sum_{n=-\infty}^{+\infty} c_{k,n}(y) e^{ ins},
\quad
c_{k,n}(y) = C_n(v_{k}(y)),\quad c_{k,-n}=\overline{c}_{k,n}.
\]
Similarly, we decompose the nonlinear term in \eqref{eq:vv}
\[
q_k(s,y)= \sum_{n=-\infty}^{+\infty} h_{k,n}(y) e^{ ins},\quad
h_{k,n}(y) = C_n(q_{k}(y)) ,\quad h_{k,-n}=\overline{h}_{k,n}.
\]
From \eqref{eq:vv}, it follows that, for all $n\geq 0$
\begin{equation}\label{eq:vn}
-c_{k,n}'' + \lambda_{k,n} c_{k,n} = h_{k,n} 
\end{equation}
where for $n\geq 0$,
\begin{equation}\label{eq:ml}
 \mu_{k,n}= \frac {4\pi^2n^2}{T_k^2} - 2, \quad \lambda_{k,n}=-\frac{\mu_{k,n}}{\alpha_k^2}.
\end{equation}
\begin{remark}
Note that compared to \cite{KM26}, taking the mass equals to $2$ instead of~$1$ in the model~\eqref{eq:et} changes the numerical values.
\end{remark}
Denote, for $p,q\in[1,\infty)$, the space time norms
\begin{align*}
 &\|v\|_{L^p_sL^q_y}= \left(\int_0^{2\pi}\left(\int_\R |v(s,y)|^q \ud y\right)^\frac{p}q \ud s\right)^\frac1p,
 \quad \|v\|_{L^\infty_sL^q_y}=\sup_{s\in[0,2\pi]} \left(\int_\R |v(s,y)|^q \ud y\right)^\frac1q,\\
 &\|v\|_{L^p_sL^\infty_y}=\left(\int_0^{2\pi}\left(\sup_{y\in\R}|v(s,y)|^p\right)\ud s\right)^\frac1p, \quad \|v\|_{L^\infty_sL^\infty_y}=\sup_{ [0,2\pi] \times \R} \left|v(s,y)\right|.
\end{align*}

\section{First energy estimates}

The potential in front of the quadratic term being not localized, basic estimates obtained by energy methods
and the periodicity in the lemma below are worse than their counterpart in \cite[Lemma 2]{KM26}.
However, we will be able to improve those estimates once a dominant mode is identified (see Lemma \ref{le:im}).

\begin{lemma}[Rough energy estimates]\label{le:bv}
The following estimate hold, for any $k\geq 0$.
\begin{enumerate}[label=\textnormal{(\roman*)}]
\item\emph{Upper bounds.}
\begin{align*}
& \|v_k\|_{L^\infty_sL^2_y} +\alpha_k \|\partial_y v_k\|_{L^\infty_sL^2_y}+\alpha_k^\frac12 \|v_k\|_{L^\infty_sL^\infty_y} + T_k^{-1}\|\partial_s v_k\|_{L^\infty_sL^2_y} \lesssim 1,\\
& \|v_k\|_{L^2_sL^2_y}+\alpha_k^\frac23\|\partial_yv_k\|_{L^2_sL^2_y}+\alpha_k^\frac13\|v_k\|_{L^2_sL^\infty_y}+T_{k}^{-1}\|\partial_sv_k\|_{L^2_sL^2_y}
\lesssim 1,\\
& \alpha_k^\frac13 \|v_k\|_{L_s^4L^\infty_y} +\alpha_k^{\frac16} \|v_k\|_{L^4_sL^4_y}\lesssim 1.
\end{align*}
\item\emph{Lower bound in $L^2$.}
\[
\|v_k\|_{L^2_sL^2_y} \gtrsim 1.
\]
\item\emph{Lower bound in $L^\infty$.} Up to a subsequence,
\[
\|v_k\|_{L^\infty_sL^\infty_y}\gtrsim 1.
\]
\end{enumerate}
\end{lemma}
\begin{proof}
We start by estimates deduced directly from (H2)-(H3) and the rescaling.
We have, for all $s$,
\[
\|v_k(s)\|_{L^2} = \alpha_k^{-\frac12} \left\|\eta_k\left(\frac{T_k}{2\pi}s\right)\right\|_{L^2} \lesssim 1,
\]
and
\[
\|\partial_y v_k(s)\|_{L^2} = \alpha_k^{-\frac32} \left\|\partial_x \eta_k\left(\frac{T_k}{2\pi}s\right)\right\|_{L^2} \lesssim \alpha_k^{-1}.
\]
Moreover,
\[
\|v_k\|_{L^\infty}\lesssim \|v_k\|_{L^2}^\frac12\|\partial_y v_k\|_{L^2}^\frac12\lesssim \alpha_k^{-\frac12}.
\]
Besides, (H3) readily provides the lower bound
\[
\|v_k\|_{L^\infty_sL^\infty_y} \gtrsim 1.
\]

Now, we use energy estimates to prove the other bounds stated in the lemma.
First, let
\[
\mathcal I_1 = \frac{4\pi^2}{T_k^2} \int v_k \partial_s v_k.
\]
Then, using \eqref{eq:vv} and integrating by parts,
\begin{align*}
\mathcal I_1'
& = \frac{4\pi^2}{T_k^2} \int (\partial_s v_k)^2 + \frac{4\pi^2}{T_k^2} \int v_k \partial_s^2 v_k \\
& = \frac{4\pi^2}{T_k^2} \int (\partial_s v_k)^2
- \alpha_k^2 \int (\partial_y v_k)^2 - 2 \int v_k^2 + \alpha_k a \int v_k^3 + \alpha_k^2 b \int v_k^4 .
\end{align*}
Integrating on $[0,2\pi]$ and using $\mathcal I_1(0)=\mathcal I_1(2\pi)$, we obtain the identity
\[
\frac{4\pi^2}{T_k^2} \int_0^{2\pi}\int (\partial_s v_k)^2
= \int_0^{2\pi}\int \left( \alpha_k^2 (\partial_y v_k)^2 + 2 v_k^2
+ \alpha_k a v_k^3 + \alpha_k^2 b v_k^4 \right).
\]
Moreover,
\begin{align*}
& \alpha_k \int |v_k|^3 \lesssim \alpha_k\|v_k\|_{L^\infty} \|v_k\|_{L^2}^2 \lesssim \alpha_k^\frac12 \|v_k\|_{L^2}^2,\\
& \alpha_k^2 \int |v_k|^4 \lesssim \alpha_k^2 \|v_k\|_{L^\infty}^2 \|v_k\|_{L^2}^2 \lesssim \alpha_k \|v_k\|_{L^2}^2 . 
\end{align*}
Thus, we have proved
\begin{equation}\label{eq:di}
\frac 1{T_k^2} \int_0^{2\pi} \int (\partial_s v_k)^2 \lesssim 
 \alpha_k^2 \int_0^{2\pi} \int (\partial_y v_k)^2+ \int_0^{2\pi} \int v_k^2 \lesssim 1.
\end{equation}

Second, for $A>1$, define
\[
\zeta_A(y)=\frac 1{\cosh\left(\frac yA \right)},\quad
\Theta_A(y)=\int_0^y \zeta_A
\]
and set
\[
\mathcal I_2 = \frac{4\pi^2}{T_k^2} \int \left( \Theta_A \partial_y v_k + \frac 12 \zeta_A v_k\right) \partial_s v_k.
\]
Note that $|\Theta_A(y)|\leq |y|$ and $|\Theta_A(y)|\lesssim A$ on $\R$.
Then, using \eqref{eq:vv}, we have
\begin{equation*}
\mathcal I_2' = \alpha_k^2 \biggl(
- \int \zeta_A (\partial_y v_k)^2 + \frac 14 \int \zeta_A'' v_k^2
+\frac a{6\alpha_k}\int \zeta_A v_k^3 + \frac b4 \int \zeta_A v_k^4 \biggr) .
\end{equation*}
Integrating on $[0,2\pi]$, using $\mathcal I_2(0)=\mathcal I_2(2\pi)$ and then passing to the limit $A\to +\infty$,
we obtain
\begin{equation}\label{eq:3s}
\int_0^{2\pi} \int (\partial_y v_k)^2 
= \frac a{6 \alpha_k} \int_0^{2\pi} \int v_k^3 + \frac b4 \int v_k^4.
\end{equation}
We estimate the cubic term using the Young's inequality as follows
\begin{align*}
\frac 1{\alpha_k}\left| \int_0^{2\pi} \int v_k^3 \right|
&\leq \frac 1{\alpha_k}\int_0^{2\pi} \|v_k\|_{L^\infty} \|v_k\|_{L^2}^2\\
& \leq \frac 1{\alpha_k}\int_0^{2\pi} \|\partial_y v_k\|_{L^2}^{\frac12} \|v_k\|_{L^2}^{\frac52}\\
& \leq \frac 1{\alpha_k}\left( \int_0^{2\pi} \int (\partial_y v_k)^2 \right)^\frac14
\left(\int_0^{2\pi}\left(\int v_k^2\right)^{\frac{5}3}\right)^\frac34\leq \delta\|\partial_y v_k\|^2_{L^2_sL^2_x}+C_\delta \alpha_k^{-\frac43},
\end{align*}
where $\delta>0$ is a small constant. 
Similarly,
\begin{align*}
\left| \int_0^{2\pi} \int v_k^4\right| 
& \lesssim \int_0^{2\pi} \|\partial_y v_k\|_{L^2} \|v_k\|_{L^2}^{3} \\
& \lesssim \left( \int_0^{2\pi} \int (\partial_y v_k)^2 \right)^\frac12
\left(\int_0^{2\pi}\left(\int v_k^2\right)^3\right)^\frac12 \lesssim \alpha_k^{-\frac23}.
\end{align*}
Inserted in \eqref{eq:3s}, this implies
\begin{equation}\label{eq:dd} 
\int_0^{2\pi}\int (\partial_y v_k)^2 \lesssim \alpha_k^{-\frac43}.
\end{equation}
As a consequence, we also get
\[
\int_0^{2\pi} \|v_k\|_{L^\infty}^4 
\lesssim \int_0^{2\pi} \|\partial_y v_k\|_{L^2}^2 \|v_k\|_{L^2}^2
\lesssim \sup_{\R} \|v_k\|_{L^2}^2 \int_0^{2\pi} \|\partial_y v_k\|_{L^2}^2
\lesssim \alpha^{-\frac43}
\]
and
\[
\int_0^{2\pi} \int |v_k|^4 \lesssim \int_0^{2\pi} \|v_k\|_{L^\infty}^2 \|v_k\|_{L^2}^2
\lesssim \|v_k\|_{L^\infty_sL^2_y}^2 \|v_k\|_{L^2_sL^\infty_y}^2\lesssim \alpha_k^{-\frac23}.
\]

Lastly, we use the energy for $v_k$, that is
\[
\mathcal E(s) = \frac12 \frac{4\pi^2}{T_k^2} \int (\partial_s v_k)^2 
+ \frac12 \alpha_k^2 \int (\partial_y v_k)^2 + \int v_k^2 
- \frac a3 \alpha_k \int v_k^3 - \frac b4 \alpha_k^2\int v_k^4.
\]
It holds $\mathcal E(s) = \mathcal E(0)$, for all $s\in \R$.
As before, we have the estimate
\[
\alpha_k \int |v_k|^3 + \alpha_k^2 \int v_k^4 \lesssim \alpha_k^\frac 12\|v_k\|_{L^2}^2\lesssim \alpha_k^\frac 12 .
\]
Moreover, for any $s\in\R$, by \eqref{eq:di}
\[
\mathcal E(s) = \frac 1{2\pi} \int_0^{2\pi} \mathcal E \lesssim 1.
\]
Thus, $\mathcal E(s) \lesssim 1$, which implies that for all $s\in\R$,
\[
\frac 1{T_k^2} \int (\partial_s v_k)^2(s) \lesssim 1.
\]
Moreover, by the definition of $\alpha_k$
\[
\|v_k(0)\|_{L^2}^2 + \alpha_k^2 \|\partial_y v_k(0)\|_{L^2}^2
 = \alpha_k^{-1} \|\eta_k(0)\|_{L^2}^2+
\alpha_k^{-1} \|\partial_x \eta_k(0)\|_{L^2}^2 = 1
\]
and thus for any $s\in\R$,
\begin{equation}\label{eq:d1}
\mathcal E(s)=\mathcal E(0) \gtrsim 1.
\end{equation}
By \eqref{eq:di} and \eqref{eq:dd}, we have
\[
\frac 1{T_k^2} \int_0^{2\pi} \int (\partial_s v_k)^2 \lesssim 
\alpha_k^2 \int_0^{2\pi} \int (\partial_y v_k)^2+ \int_0^{2\pi} \int v_k^2
\lesssim \int_0^{2\pi} \int v_k^2 + \alpha_k^\frac23.
\]
Thus, by \eqref{eq:d1} 
\[
1 \lesssim \mathcal E(s) \lesssim 
\frac 1{T_k^2} \int_0^{2\pi} \int (\partial_s v_k)^2 + \int_0^{2\pi} \int v_k^2 + \alpha_k^\frac12
\lesssim \int_0^{2\pi} \int v_k^2 + \alpha_k^\frac12,
\]
which implies $\|v_k\|_{L^2_sL^2_y}\gtrsim 1$.

Lastly, the lower bound $\|v_k\|_{L^\infty_sL^\infty_y}\gtrsim 1$ is a direct consequence of assumption (H3) and the definition of $v_k$.
\end{proof}

\begin{remark}\label{rk:pa}
By the Parseval identity,
\begin{align*}
\frac 1{2\pi} \int_0^{2\pi} |v_k(s,y)|^2 & = \sum_{n } |c_{k,n}(y)|^2 ,\\
\frac 1{2\pi} \int_0^{2\pi} |\partial_y v_k(s,y)|^2 & = \sum_{n} |c_{k,n}'(y)|^2 ,\\
\frac 1{2\pi} \int_0^{2\pi} |\partial_s v_k(s,y)|^2 & = \sum_{n} n^2 |c_{k,n}(y)|^2.
\end{align*}
Thus, integrating in $y$, using the Fubini Theorem and then Lemma \ref{le:bv}, one obtains
\begin{equation*}
1\lesssim \sum_{n} \|c_{k,n}\|_{L^2}^2 \lesssim 1,\quad
\sum_{n} \|c_{k,n}'\|_{L^2}^2 \lesssim \alpha_k^{-\frac43},\quad
T_k^{-2} \sum_{n} n^2 \|c_{k,n}\|_{L^2}^2 \lesssim 1.
\end{equation*}
\end{remark}

\section{Emergence of a dominant mode}

A key point in the analysis of \cite[Lemma 3]{KM26} (see also \cite{ggsz,sk}) is to identify a unique dominant mode $n_\star$.
We show that it is still the case using the weaker estimates proved in Lemma \ref{le:bv}.

\begin{lemma}[Dominant mode]\label{le:vp}
There exists an integer $n_\star\geq 1$ such that, up to a subsequence,
\begin{equation*}
 \lim_{k\to +\infty} T_k =\sqrt{2}\pi n_\star.
\end{equation*}
Moreover, decomposing
\begin{equation*}
 v_k = v_{k,\star} + v_{k,\perp}
\end{equation*}
where
\begin{align*}
 v_{k,\star}(s,y) & = c_{k,n_\star}(y) e^{ in_\star s} + \overline{c}_{k,n_\star}(y) e^{- in_\star s} ,\\
 v_{k,\perp}(s,y) & = \sum_{n\in\Z\setminus \{-n_\star,n_\star\}} c_{k,n} e^{ins},
\end{align*}
it holds
\begin{equation*}
\|v_{k,\star}\|_{L^2_sL^2_y}\gtrsim 1,\quad 
\|\partial_s v_{k,\perp}\|_{L^2_sL^2_y}+\|v_{k,\perp}\|_{L^2_sL^2_y}\lesssim \alpha_k^\frac13.
\end{equation*}
\end{lemma}
\begin{proof}
By assumption (H1), up to the extraction of a subsequence, there exists 
\[
T_\star = \lim_{k\to+\infty} T_k\in [0,+\infty).
\]
Recall the definition of $\mu_{k,n}$
\[
\mu_{k,n}=\frac {4\pi^2n^2}{T_k^2} - 2.
\]
If $\frac 1{\sqrt{2}\pi}T_\star\in \N$ then we assume after the extraction of a subsequence that
$\frac1{\sqrt{2}\pi}|T_k-T_\star|<\frac12$, for all $k\geq 1$.
Otherwise, we assume $\frac1{\sqrt{2}\pi}|T_k-T_\star|<\frac12\DIST(\frac1{\sqrt{2}\pi}T_\star,\N)$.
In both cases, for all $k\geq 1$, for all $n\geq 1$, one has the equivalences
\begin{equation*}
 n<\frac{T_\star}{\sqrt{2}\pi} \iff n<\frac{T_k}{\sqrt{2}\pi} \iff \mu_{k,n}<0,\quad
 n>\frac{T_\star}{\sqrt{2}\pi} \iff n>\frac{T_k}{\sqrt{2}\pi} \iff \mu_{k,n}>0.
\end{equation*}
Moreover, there exists $\delta>0$ (independent of $k$ and $n$) such that for all $n\in\N$,
\begin{equation}\label{eq:lb}
 n\neq \frac{T_\star}{\sqrt{2}\pi} \implies |\mu_{k,n}| \geq \delta (1+n^2).
\end{equation}
For the moment, when $T_\star=0$ we set $v_{k,\perp}(s,y)=v_{k}(s,y)$ and  otherwise we put
\begin{equation*}
 v_{k,\perp}(s,y) = \sum_{n\not\in\{-\frac 1{\sqrt{2}\pi}T_\star,\frac 1{\sqrt{2}\pi}T_\star\}} c_{k,n}(y) e^{ins}.
\end{equation*}
We will prove that $v_{k,\perp}\neq v_k$ by estimating the corresponding $(a_{k,n},b_{k,n})$ which will imply
that $\frac 1{\sqrt{2}\pi}T_\star\in \N\setminus\{0\}$.

By the definition of $\qqq_k$ and using the estimates of Lemma \ref{le:bv}, one has
\begin{equation}\label{eq:2s}
\begin{aligned}
\|\qqq_k \|_{L^2_sL^2_y}^2 & \lesssim \frac 1{\alpha_k^2} \int_0^{2\pi}\int v_k^4 + \int_0^{2\pi}\int v_k^6\\
& \lesssim \alpha_k^{-2} \|v_k\|_{L^4_sL^4_y}^4 + \|v_k\|_{L_s^4L_y^\infty}^4\|v_k\|_{L_s^\infty L_y^2}^2
\lesssim {\alpha_k^{-\frac{8}3}}.
\end{aligned}
\end{equation}
Thus, by the Parseval identity
\begin{equation}\label{eq:bq}
 \sum_{n\in \Z} \|h_{k,n}\|_{L^2}^2 \lesssim \|\qqq_k \|_{L^2_sL^2_y}^2\lesssim {\alpha_k^{-\frac{8}3}}.
\end{equation}
We distinguish three cases, depending on the value of $n$.

\emph{First mode.}
Let $n=0$. Multiplying \eqref{eq:vn} by $\overline{c}_{k,0}$, integrating on $\R$ and integrating by parts, one finds
\begin{equation*}
\|c_{k,0}'\|_{L^2}^2+\frac1{\alpha_k^2}\|c_{k,0}\|_{L^2}^2 = \int h_{k,0} \overline{c}_{k,0}
\end{equation*}
and thus in this case, by the Cauchy-Schwarz inequality,
\begin{equation}\label{eq:R0}
\|c_{k,0}\|_{L^2}^2 \lesssim {\alpha_k^4}\|h_{k,0}\|_{L^2}^2,\quad
\|c_{k,0}'\|_{L^2}^2 \lesssim {\alpha_k^2}\|h_{k,0}\|_{L^2}^2.
\end{equation}

\emph{Exponential regime.} In the case where $\frac{T_\star}{\sqrt{2}\pi}>1$, let $n\in\N$ be such that $1\leq n<\frac{T_\star}{\sqrt{2}\pi}$.
Multiplying \eqref{eq:vn} by $\overline{c}_{k,n}$, integrating on $\R$ and integrating by parts, one finds
\begin{equation*}
\|c_{k,n}'\|_{L^2}^2+\frac{|\mu_{k,n}|}{\alpha_k^2} \|c_{k,n}\|_{L^2}^2 = - \int h_{k,n} \overline{c}_{k,n}
\end{equation*}
and thus in this case, by \eqref{eq:lb} and the Cauchy-Schwarz inequality,
\begin{equation}\label{eq:R1}
\|c_{k,n}\|_{L^2}^2 \lesssim \frac{\alpha_k^4}{(1+n^2)^2} \|h_{k,n}\|_{L^2}^2,\quad
\|c_{k,n}'\|_{L^2}^2 \lesssim \frac{\alpha_k^2}{1+n^2} \|h_{k,n}\|_{L^2}^2.
\end{equation}

\emph{Oscillatory regime.} Let $n\in\N$ be such that $n>\frac{T_\star}{\sqrt{2}\pi}$.
Multiplying the first line of \eqref{eq:vn} by $\overline{c}_{k,n}$, integrating on $\R$ and integrating by parts, one finds
\begin{equation*}
 \frac{|\mu_{k,n}|}{\alpha_k^2} \|c_{k,n}\|_{L^2}^2 = \|c_{k,n}'\|_{L^2}^2 + \int h_{k,n} \overline{c}_{k,n}
\end{equation*}
and thus in this case, by \eqref{eq:lb} and the Cauchy-Schwarz inequality,
\begin{equation}\label{eq:R2}
 \|c_{k,n}\|_{L^2}^2 \lesssim \frac{\alpha_k^2}{1+n^2}\|c_{k,n}'\|_{L^2}^2
 + \frac{\alpha_k^4}{(1+n^2)^2}\|h_{k,n}\|^2 .
\end{equation}
Similarly, using the second line of \eqref{eq:vn}.
In contrast with \eqref{eq:R0} and \eqref{eq:R1}, we do not have a better estimate on 
$c_{k,n}'$ in the oscillatory regime.

Using the definition of $v_\perp$ and the Parseval identity, we have when $T_\star\neq 0$ 
\[
\|\partial_s v_{k,\perp}\|_{L^2_sL^2_y}^2+\|v_{k,\perp}\|_{L^2_sL^2_y}^2 
\lesssim \sum_{n\not\in\{-\frac 1{\sqrt{2}\pi}T_\star,\frac 1{\sqrt{2}\pi}T_\star\}} (1+n^2) |c_{k,n}|^2,
\]
with similar estimate when $T_\star=0$. 
Now, we  deduce from \eqref{eq:R0}, \eqref{eq:R1} and \eqref{eq:R2} that
\begin{equation}\label{eq:1s}
\|\partial_s v_{k,\perp}\|_{L^2_sL^2_y}^2+\|v_{k,\perp}\|_{L^2_sL^2_y}^2 
\lesssim \alpha_k^2 \|\partial_y v_k\|_{L^2_sL^2_y}^2 + \alpha_k^4 \|\qqq_k\|_{L^2_sL^2_y}^2.
\end{equation}
Therefore, using Lemma \ref{le:bv} and \eqref{eq:bq}, we have proved
\begin{equation*}
 \|\partial_s v_{k,\perp}\|_{L^2_sL^2_y}+\|v_{k,\perp}\|_{L^2_sL^2_y} \lesssim \alpha_k^\frac13 .
\end{equation*}
Since $\|v_k\|_{L^2_sL^2_y}\gtrsim 1$ from Lemma \ref{le:bv}, 
we deduce that $v_{k,\perp}\neq v_k$ and thus there exists a positive integer $n_\star$ such that
$T_\star = {2}\pi n_\star$. 
(Note that this argument rules out the case $T_\star=0$.)
As a consequence, we also obtain that $\|v_{k,\star}\|_{L^2_sL^2_y} \gtrsim 1$. 
Moreover, the definition of $v_{k,\perp}$ above now matches the one given in the 
statement of the lemma.
\end{proof}

We introduce the notation
\[
\zs=\left\{-n_\star,n_\star\right\},\quad \zperp=\Z\setminus\zs,
\]
so that
\[
v_{k,\star}(s,y) = \sum_{n\in\zs} c_{k,n}(y) e^{ins},\quad
v_{k,\perp}(s,y) = \sum_{n\in \zperp} c_{k,n}(y) e^{ins}.
\]
\section{Refined energy estimates}

We have identified a dominant mode $n_\star\geq 1$ in Lemma \ref{le:vp}.
We now use this structure and the arguments of Lemma \ref{le:bv} and Lemma \ref{le:vp} to improve the estimates on $v_k$ and $v_{k,\perp}$.

\begin{lemma}[Refined energy estimates]\label{le:im}
The following estimate hold, for any $k\geq 0$.
\begin{enumerate}[label=\textnormal{(\roman*)}]
\item\emph{Upper bounds.}
\begin{equation*}
\|\partial_y v_k\|_{L_s^2L_y^2}+\|\partial_s v_{k}\|_{L^2_sL^2_y}+\|v_k\|_{L_s^2L_y^\infty}\lesssim 1.
\end{equation*}
\item\emph{Upper bounds on the non-dominant component.}
\begin{equation*}
\|\partial_s v_{k,\perp}\|_{L^2_sL^2_y}+\|v_{k,\perp}\|_{L^2_sL^2_y}
+\|v_{k,\perp}\|_{L^2_sL^\infty_y}^2+\|v_{k,\perp}\|_{L^\infty_sL^2_y}\lesssim \alpha_k.
\end{equation*}
\item\emph{Lower bound on the dominant mode.}
\begin{equation*}
\|v_{k,\star}\|_{L^2_sL^2_y}\gtrsim 1.
\end{equation*}
\end{enumerate}
\end{lemma}
\begin{remark}
We point out that the estimates on $\partial_y v_k$ and on the component $v_{k,\perp}$ are now as sharp as the ones proved in \cite[Lemma 3]{KM26}, despite the presence of the nonlocalized quadratic term in the model \eqref{eq:et}.
\end{remark}
\begin{proof}
We recall from \eqref{eq:3s} the useful identity
\begin{equation}\label{eq:bi}
\int_0^{2\pi} \int (\partial_y v_k)^2 
= \frac a{6 \alpha_k} \int_0^{2\pi} \int v_k^3 + \frac b4 \int v_k^4.
\end{equation}
The key idea to make a better use of \eqref{eq:bi} is to decompose $v_k = v_{k,\star} + v_{k,\perp}$ for the cubic term
and take advantage of the cancellation
\[
\int_0^{2\pi} v_{k,\star}^3 = 0
\]
(due to $n_\star\geq 1$), so that
\begin{align*}
\int_0^{2\pi} \int v_k^3 
& = \int_0^{2\pi}\int \left( 3 v_{k,\star}^2 v_{k,\perp} + 3 v_{k,\star} v_{k,\perp}^2 + v_{k,\perp}^3 \right)\\
& = \int_0^{2\pi}\int v_{k,\perp} \left(v_k^2 + v_{k} v_{k,\star} + v_{k,\star}^2\right).
\end{align*}
Thanks to the above identity, we have
\[
\left| \int_0^{2\pi} \int v_k^3 \right|
\lesssim \int_0^{2\pi} \left( \| v_{k,\perp} v_k^2\|_{L^1} + \| v_{k,\perp} v_{k\star}^2\|_{L^1}\right).
\]
Thus,
\begin{align*}
\left| \int_0^{2\pi} \int v_k^3 \right|
& \lesssim
\int_0^{2\pi} \|v_{k,\perp}\|_{L^2} \left( \|v_{k}\|_{L^2} \|v_{k}\|_{L^\infty} + \|v_{k,\star}\|_{L^2} \|v_{k,\star}\|_{L^\infty}\right)\\
& \lesssim
\int_0^{2\pi} \|v_{k,\perp}\|_{L^2}\left(\|v_k\|_{L^2}^\frac32\|\partial_y v_k\|_{L^2}^\frac12
+ \|v_{k,\star}\|_{L^2}^\frac32\|\partial_y v_{k,\star}\|_{L^2}^\frac12 \right)\\
& \lesssim
\|v_{k,\perp}\|_{L^2_sL^2_y} \left(\|\partial_y v_k\|_{L_s^2L_y^2}^\frac12 \| v_k\|_{L_s^\infty L_y^2}^\frac32
+\|\partial_y v_{k,\star}\|_{L_s^2L_y^2}^\frac12 \| v_{k,\star}\|_{L_s^\infty L_y^2}^\frac32\right).
\end{align*}
Using $\|\partial_y v_{k,\star}\|_{L_s^2L_y^2}\leq \|\partial_y v_{k}\|_{L_s^2L_y^2}$,
$\| v_{k,\star}\|_{L_s^2L_y^2}\leq \| v_{k}\|_{L_s^2L_y^2}\lesssim 1$,
$\|v_{k}\|_{L_s^\infty L_y^2}\lesssim1$, and 
\[
\| v_{k,\star}\|_{L_s^\infty L_y^2}\lesssim \|a_{k,\star}\|_{L^2} + \|b_{k,n_\star}\|_{L^2} \lesssim 1,
\]
by Lemma \ref{le:bv} and the Parseval identity, we find
\[
\left| \int_0^{2\pi} \int v_k^3 \right| \lesssim \|v_{k,\perp}\|_{L^2_sL^2_y} \|\partial_y v_k\|_{L_s^2L_y^2}^\frac12 .
\]
Besides, one has
\begin{equation*}
\int_0^{2\pi} \int v_k^4\lesssim \int_0^{2\pi} \|v_k\|_{L^2}^2 \|v_k\|_{L^\infty}^2 
\lesssim \|v_k\|_{L^\infty_sL^2_y}^\frac32\|\partial_y v_k\|_{L_s^2L_y^2} 
\lesssim \|\partial_y v_k\|_{L_s^2L_y^2} .
\end{equation*}
Inserting this estimate into \eqref{eq:bi}, we obtain
\[
\|\partial_y v_k\|_{L_s^2L_y^2}^2 \lesssim
\alpha_k^{-1} \|\partial_y v_k\|_{L_s^2L_y^2}^\frac12 \|v_{k,\perp}\|_{L^2_sL^2_y} 
+ \|\partial_y v_k\|_{L_s^2L_y^2},
\]
from which we deduce
\begin{equation}\label{eq:4s}
\|\partial_y v_k\|_{L_s^2L_y^2} \lesssim \alpha_k^{-\frac23}\|v_{k,\perp}\|_{L^2_sL^2_y}^\frac23 + 1.
\end{equation}

Now, we go back to \eqref{eq:2s} to give a different estimate of $q_k$, and we use Lemma \ref{le:bv}
\begin{align*}
\|\qqq_k \|_{L^2_sL^2_y}^2 
& \lesssim \alpha_k^{-2} \|v_k^2\|_{L^2_sL^2_y}^2 + \|v_k^3\|_{L^2_sL^2_y}^2 \\
& \lesssim \alpha_k^{-2} \|\partial_y v_k\|_{L^2_sL^2_y}\|v_k\|_{L^2_sL^2_y} \|v_k\|_{L^\infty_sL^2_y}^2
+\|\partial_y v_k\|_{L^2_sL^2_y}^2 \|v_k\|_{L^\infty_sL^2_y}^4 \\
& \lesssim \alpha_k^{-2} \|\partial_y v_k\|_{L^2_sL^2_y}+\|\partial_y v_k\|_{L^2_sL^2_y}^2 \\
& \lesssim \alpha_k^{-2} \|\partial_y v_k\|_{L^2_sL^2_y}.
\end{align*}
Inserting this estimate in \eqref{eq:1s}, we obtain
\begin{equation}\label{eq:5s}
\|\partial_s v_{k,\perp}\|_{L^2_sL^2_y}^2 + \|v_{k,\perp}\|_{L^2_sL^2_y}^2
\lesssim \alpha_k^2 \|\partial_y v_k\|_{L^2_sL^2_y}^2 + \alpha_k^2 \|\partial_y v_k\|_{L^2_sL^2_y}.
\end{equation}
To complete the argument, we combine \eqref{eq:4s} and \eqref{eq:5s},
\begin{align*}
\|\partial_y v_k\|_{L_s^2L_y^2} 
& \lesssim \alpha_k^{-\frac23}
\left( \alpha_k^\frac23 \|\partial_y v_k\|_{L^2_sL^2_y}^\frac23 + \alpha_k^\frac23 \|\partial_y v_k\|_{L^2_sL^2_y}^\frac13\right) + 1 \\
& \lesssim \|\partial_y v_k\|_{L^2_sL^2_y}^\frac23 + \|\partial_y v_k\|_{L^2_sL^2_y}^\frac13 +1.
\end{align*}
This proves that
\begin{equation}\label{eq:6s}
\|\partial_y v_k\|_{L_s^2L_y^2} \lesssim 1,
\end{equation}
and inserting this estimate back in \eqref{eq:5s}, we also obtain
\[
\|\partial_s v_{k,\perp}\|_{L^2_sL^2_y}+\|v_{k,\perp}\|_{L^2_sL^2_y}\lesssim \alpha_k.
\]
Moreover,
\begin{align*}
\|v_k\|_{L^2_sL^\infty_y}^2 & \lesssim \|\partial_y v_k\|_{L^2_sL^2_y} \|v_k\|_{L^2_sL^2_y} \lesssim 1 ,\\
\|v_{k,\perp}\|_{L^2_sL^\infty_y}^2 & \lesssim \|\partial_y v_{k,\perp}\|_{L^2_sL^2_y} \|v_{k,\perp}\|_{L^2_sL^2_y}
\lesssim \alpha_k \|\partial_y v_k\|_{L^2_sL^2_y} \lesssim \alpha_k,
\end{align*}
and $\alpha_k \|q_k\|_{L_s^2L_y^2} \lesssim 1$.
Since $\|v_{k,\perp}\|_{L^2_sL^\infty_y}\lesssim \alpha_k^\frac12$ and $v_k=v_{k,\star}+v_{k,\perp}$, the triangle inequality implies $\|v_{k,\star}\|_{L^2_sL^\infty_y} \gtrsim 1$.

Finally, we prove the bound on $\|v_{k,\perp}\|_{L^\infty_sL^2_y}$.
From \eqref{eq:R1} and \eqref{eq:R2} in the proof of Lemma \ref{le:vp}, we recall that for any $n\neq n_\star$,
\begin{equation}\label{eq:l2}
\|c_{k,n}\|_{L^2} \lesssim \frac{\alpha_k}{\sqrt{1+n^2}}
\left( \|c_{k,n}'\|_{L^2} + \alpha_k \|h_{k,n}\|_{L^2}\right)
\end{equation}
and so
\begin{equation*}
\|c_{k,n}\|_{L^2} \lesssim \alpha_k \left( \frac 1{1+n^2} + \|c_{k,n}'\|_{L^2}^2 + \alpha_k^2 \|h_{k,n}\|_{L^2}^2\right).
\end{equation*}
Summing up on $n\neq n_\star$ and using the Parseval identity and then the estimates above, we deduce that
\begin{equation*}
\sum_{n\in \zperp} \|c_{k,n}\|_{L^2} 
\lesssim \alpha_k \left(1+ \|\partial_y v_k\|_{L^2_sL^2_y}^2 + \alpha_k^2 \|\qqq_k\|_{L^2_sL^2_y}^2\right).
\end{equation*}
Moreover, 
\[
\|q_{k}\|_{L^2_sL^2_y} 
\lesssim \alpha_k^{-1} \|v_k\|_{L^\infty_sL^2_y}\|v_k\|_{L^2_sL^\infty_y}
+ \|v_k\|_{L^\infty_sL^2_y}\|v_k\|_{L^4_sL^\infty_y}^2.
\]
By the estimate $\|v_k\|_{L^2_sL^\infty_y}\lesssim 1$ proved above and the estimates of Lemma \ref{le:bv}, we obtain
\begin{equation}\label{eq:qk}
\|q_{k}\|_{L^2_sL^2_y} \lesssim \alpha_k^{-1}.
\end{equation}
Note that \eqref{eq:qk} improves \eqref{eq:2s}.
Therefore, using also $\|\partial_y v_k\|_{L^2_sL^2_y}\lesssim 1$ proved above, we obtain
\begin{equation}\label{eq:pu}
\sum_{n\in\zperp} \|c_{k,n}\|_{L^2} \lesssim \alpha_k.
\end{equation}
For all $s\in \R$, it is clear that $|v_{k,\perp}(s)|\lesssim \sum_{n\in\zperp} |c_{k,n}|$ 
on $\R$, and so by the triangle inequality, for all $s\in\R$,
\begin{equation}\label{eq:8s}
 \|v_{k,\perp}(s)\|_{L^2} \lesssim \sum_{n\in\zperp} \|c_{k,n}\|_{L^2} \lesssim \alpha_k.
\end{equation}
This proves the estimate $\|v_{k,\perp}\|_{L^\infty_sL^2_y}\lesssim \alpha_k$.

Recall that the lower bound on $\|v_{k,\star}\|_{L^2_sL^2_y}$ was proved in Lemma \ref{le:vp}.
\end{proof}

\begin{remark}\label{rk:pb}
This is a follow-up of Remark \ref{rk:pa}.
Using Lemma \ref{le:im}, one obtains upper bounds on the Fourier coefficients $(c_{k,n})_n$ by the Parseval identity
\begin{align}
 \sum_{n\in\Z} \left( \|c_{k,n}'\|_{L^2}^2 + (1+n^2) \|c_{k,n}\|_{L^2}^2 \right)& \lesssim 1, \label{eq:p1} \\
 \sum_{n\in\zperp} (1+n^2) \|c_{k,n}\|_{L^2}^2 &\lesssim \alpha_k^2, \label{eq:p2}
\end{align}
and the lower bound $\|c_{k,\star}\|_{L^2} \gtrsim 1$.
In particular,
\begin{equation}\label{eq:p3}
\|c_{k,n_\star}\|_{L^2}+\|c_{k,n_\star}'\|_{L^2}+\|c_{k,n_\star}\|_{L^\infty}\lesssim 1,
\end{equation}
and, for any $n\in\zperp$,
\begin{equation}\label{eq:p4}
\|c_{k,n}'\|_{L^2}\lesssim 1,\quad 
\|c_{k,n}\|_{L^2}\lesssim \alpha_k, \quad \|c_{k,n}\|_{L^\infty}\lesssim \alpha_k^\frac12.
\end{equation}
\end{remark}

\section{Fourier modes of the nonlinear terms}

First, we provide technical estimates on nonlinear terms as consequences of Lemma \ref{le:im}.
\begin{lemma}\label{le:ou}
For any $k\geq 0$,
\begin{gather*}
\|v_k^2\|_{L^1_sL^1_y}+\|v_k^2\|_{L^2_sL^2_y} \lesssim 1,\\
\|v_k v_{k,\perp}\|_{L^1_sL^1_y}+\|v_k v_{k,\perp}\|_{L^2_sL^2_y} \lesssim \alpha_k,
\\
\|v_{k,\perp}^2 \|_{L^1_sL^1_y}\lesssim \alpha_k^2,\quad \|v_{k,\perp}^2 \|_{L^2_sL^2_y} \lesssim \alpha_k^\frac32,
\end{gather*}
and
\begin{gather*}
\|v_k^3\|_{L^1_sL^1_y}+\|v_k^3\|_{L^2_sL^2_y} \lesssim 1,
\\
\|v_{k}^2 v_{k,\perp}\|_{L^1_sL^1_y}+\|v_{k}^2 v_{k,\perp}\|_{L^2_sL^2_y} \lesssim \alpha_k,
\\
\| v_{k,\perp}^3\|_{L^1_sL^1_y}\lesssim \alpha_k^\frac 52,\quad
\| v_{k,\perp}^3\|_{L^2_sL^2_y} \lesssim \alpha_k^2.
\end{gather*}
\end{lemma}
\begin{proof}
By the estimates of Lemma \ref{le:bv} and  Lemma \ref{le:im},
\begin{align*}
\|v_{k}^2\|_{L^1_sL^1_y} &\lesssim \|v_{k}\|_{L^2_sL^2_y}^2 \lesssim 1 ,\\
\|v_{k}^2\|_{L^2_sL^2_y} & \lesssim \|v_{k}\|_{L^2_sL^\infty_y} \|v_k\|_{L^\infty_sL^2_y} \lesssim 1,
\end{align*}
and
\begin{align*}
\|v_{k}v_{k,\perp} \|_{L^1_sL^1_y} &\lesssim \|v_{k}\|_{L^2_sL^2_y} \|v_{k,\perp}\|_{L^2_sL^2_y} \lesssim \alpha_k ,\\
\|v_{k}v_{k,\perp} \|_{L^2_sL^2_y} & \lesssim \|v_{k}\|_{L^2_sL^\infty_y} \|v_{k,\perp}\|_{L^\infty_sL^2_y} \lesssim \alpha_k.
\end{align*}
Moreover,
\begin{align*}
\|v_{k,\perp}^2 \|_{L^1_sL^1_y} & \lesssim \|v_{k,\perp}\|_{L^2_sL^2_y}^2\lesssim \alpha_k^2, \\
\|v_{k,\perp}^2 \|_{L^2_sL^2_y} & \lesssim \|v_{k,\perp}\|_{L^2_sL^\infty_y} \|v_{k,\perp}\|_{L^\infty_sL^2_y} 
\lesssim \alpha_k^\frac32.
\end{align*}
Again, by Lemma \ref{le:im},
\begin{align*}
\|v_k^3\|_{L^1_sL^1_y} &\lesssim \|v_k\|_{L^\infty_sL^2_y} \|v_k\|_{L^2_sL^\infty_y}\|v_k\|_{L_s^2L^2_y} 
\lesssim 1,\\
\|v_k^3\|_{L^2_sL^2_y} &\lesssim \|v_k\|_{L^\infty_sL^2_y}^2 \|\partial_y v_k\|_{L^2_sL^2_y}
\lesssim 1,
\end{align*}
\begin{align*}
\|v_{k}^2 v_{k,\perp}\|_{L^1_sL^1_y} &\lesssim \|v_{k}\|_{L^\infty_sL^2_y}\|v_{k}\|_{L^2_sL^\infty_y} \|v_{k,\perp}\|_{L^2_sL^2_y} \lesssim \alpha_k,\\
\|v_{k}^2 v_{k,\perp}\|_{L^2_sL^2_y} &\lesssim \|v_{k,\perp}\|_{L^\infty_sL^2_y} \|v_k\|_{L^\infty_sL^2_y} \|\partial_y v_k\|_{L^2_sL^2_y}\lesssim \alpha_k,
\end{align*}
and
\begin{align*}
\| v_{k,\perp}^3\|_{L^1_sL^1_y}&\lesssim \|v_{k,\perp}\|_{L^\infty_sL^2_y} \|v_{k,\perp}\|_{L^2_sL^\infty_y}\|v_{k,\perp}\|_{L_s^2L^2_y}\lesssim \alpha_k^\frac52,\\
\| v_{k,\perp}^3\|_{L^2_sL^2_y}&\lesssim \|v_{k,\perp}\|_{L^\infty_sL^2_y}^2 \|\partial_y v_{k,\perp}\|_{L^2_sL^2_y} \lesssim \alpha_k^2.
\end{align*}
All the estimates are proved.
\end{proof}

Now, we give estimates of the Fourier modes of the quadratic and cubic terms.

\begin{lemma}[Quadratic term]\label{le:QC} 
For any $n\in \Z\setminus\left\{-2n_\star,0,2n_\star\right\}$,
\begin{align*}
\big\|C_n(v_k^2)\big\|_{L^1}+ \big\|C_n(v_k^2)\big\|_{L^2} \lesssim \alpha_k,
\end{align*}
and
\begin{align*}
\big\|C_0(v_k^2)\big\|_{L^1} +\big\|C_0(v_k^2)\big\|_{L^2}+
\big\|C_{2n_\star}(v_k^2)\big\|_{L^1} +\big\|C_{2n_\star}(v_k^2)\big\|_{L^2} \lesssim 1.
\end{align*}
Moreover,
\begin{align*}
\big\|C_0(v_k^2) - 2 |c_{k,n_\star}|^2 \big\|_{L^1} \lesssim \alpha_k^2,\\
\big\|C_{n_\star}(v_k^2) - \big( 2 c_{k,0}c_{k,n_\star} + 2\overline{c}_{k,n_\star}c_{k,2n_\star} \big) \big\|_{L^1} \lesssim \alpha_k^2,\\
\big\|C_{2n_\star}(v_k^2) - \big( c_{k,n_\star}^2 + 2 \overline{c}_{k,n_\star} c_{k,3n_\star} \big) \big\|_{L^1} \lesssim \alpha_k^2,
\end{align*}
and
\begin{align*}
\big\|C_0(v_k^2) - 2 |c_{k,n_\star}|^2 \big\|_{L^2} \lesssim \alpha_k^\frac32,\\
\big\|C_{n_\star}(v_k^2) - \big( 2 c_{k,0}c_{k,n_\star} + 2\overline{c}_{k,n_\star}c_{k,2n_\star} \big) \big\|_{L^2} \lesssim \alpha_k^\frac32,\\
\big\|C_{2n_\star}(v_k^2) - \big( c_{k,n_\star}^2 + 2 \overline{c}_{k,n_\star} c_{k,3n_\star} \big) \big\|_{L^2} \lesssim \alpha_k^\frac32.
\end{align*}
\end{lemma}
\begin{proof}
First, using the decomposition $v_k=v_{k,n_\star}+v_{k,\perp}$, we note that
\[
v_k^2 = v_{k,n_\star}^2 + 2 v_{k,n_\star} v_{k,\perp} + v_{k,\perp}^2,
\]
with
\[
v_{k,n_\star}^2 = c_{k,n_\star}^2 e^{2 in_\star s} + \overline{c}_{k,n_\star}^2 e^{- 2 in_\star s} 
+ 2 |c_{k,n_\star}|^2.
\]
Thus, for any $n\in \Z\setminus\left\{-2n_\star,0,2n_\star\right\}$, by Lemma \ref{le:ou}
\begin{align*}
&\big\|C_n(v_k^2)\big\|_{L^1} \lesssim \|v_k v_{k,\perp}\|_{L^1_sL^1_y}+\|v^2_{k,\perp}\|_{L^1_sL^1_y}\lesssim \alpha_k,\\
&\big\|C_n(v_k^2)\big\|_{L^2} \lesssim \|v_k v_{k,\perp}\|_{L^2_sL^2_y}+\|v_{k,\perp}^2 \|_{L^2_sL^2_y} \lesssim \alpha_k.
\end{align*}
For $n=0$ and $n=2n_\star$, we have
\begin{align*}
\big\|C_0(v_k^2)\big\|_{L^1} + \big\|C_{2n_\star}(v_k^2)\big\|_{L^1} \lesssim 
\|v_k^2\|_{L^1_sL^1_y} = \|v_k\|_{L^2_sL^2_y}^2 \lesssim 1,
\end{align*}
and by Lemma \ref{le:ou}
\begin{align*}
\big\|C_0(v_k^2)\big\|_{L^2} + \big\|C_{2n_\star}(v_k^2)\big\|_{L^2} \lesssim 
\|v_k^2\|_{L^2_sL^2_y}\lesssim 1.
\end{align*}
Second, we compute
\begin{align*}
C_0(v_{k,n_\star}v_{k,\perp}) & = \frac 1{2\pi} \int_0^{2\pi} v_{k,n_\star}v_{k,\perp} \ud s=0,
\\
C_{n_\star}(v_{k,n_\star}v_{k,\perp}) & = \frac 1{2\pi} \int_0^{2\pi} v_{k,n_\star}v_{k,\perp} e^{-i n_\star s} \ud s=
c_{k,0}c_{k,n_\star} + \overline{c}_{k,n_\star}c_{k,2n_\star} ,
\\
C_{2n_\star}(v_{k,n_\star}v_{k,\perp}) & = \frac 1{2\pi} \int_0^{2\pi} v_{k,n_\star}v_{k,\perp} e^{-2i n_\star s} \ud s=
\overline{c}_{k,n_\star} c_{k,3n_\star},
\end{align*}
and thus,
\begin{align*}
\big\|C_0(v_k^2) - 2 |c_{k,n_\star}|^2 \big\|_{L^1} \lesssim \|v_{k,\perp}^2\|_{L^1_sL^1_y},
\\
\big\|C_{n_\star}(v_k^2) - \big( 2 c_{k,0}c_{k,n_\star} + 2\overline{c}_{k,n_\star}c_{k,2n_\star} \big) \big\|_{L^1} \lesssim \|v_{k,\perp}^2\|_{L^1_sL^1_y},
\\
\big\|C_{2n_\star}(v_k^2) - \big( c_{k,n_\star}^2 + 2 \overline{c}_{k,n_\star} c_{k,3n_\star} \big) \big\|_{L^1} \lesssim \|v_{k,\perp}^2\|_{L^1_sL^1_y},
\end{align*}
and
\begin{align*}
\big\|C_0(v_k^2) - 2 |c_{k,n_\star}|^2 \big\|_{L^2} \lesssim \|v_{k,\perp}^2\|_{L^2_sL^2_y},\\
\big\|C_{n_\star}(v_k^2) - \big( 2 c_{k,0}c_{k,n_\star} + 2\overline{c}_{k,n_\star}c_{k,2n_\star} \big) \big\|_{L^2} \lesssim \|v_{k,\perp}^2\|_{L^2_sL^2_y},\\
\big\|C_{2n_\star}(v_k^2) - \big( c_{k,n_\star}^2 + 2 \overline{c}_{k,n_\star} c_{k,3n_\star} \big) \big\|_{L^2} \lesssim \|v_{k,\perp}^2\|_{L^2_sL^2_y}.
\end{align*}
To finish the proof, we apply Lemma \ref{le:ou}.
\end{proof}

\begin{lemma}[Cubic term]\label{le:CC}
For any $n\in \Z\setminus \left\{-3n_\star,-n_\star,n_\star,3n_\star\right\}$,
\[
\big\|C_n(v_k^3)\big\|_{L^1} + \big\|C_n(v_k^3) \big\|_{L^2}\lesssim \alpha_k,
\]
and
\[
\big\|C_{n_\star}(v_k^3)\big\|_{L^1} + \big\|C_{3n_\star}(v_k^3)\big\|_{L^1} 
+ \big\|C_{n_\star}(v_k^3) \big\|_{L^2} + \big\|C_{3n_\star}(v_k^3) \big\|_{L^2}\lesssim 1.
\]
Moreover,
\begin{align*}
\big\|C_{n_\star}(v_k^3) - 3c_{k,n_\star}|c_{k,n_\star}|^2 \big\|_{L^1} 
+\big\|C_{n_\star}(v_k^3) - 3c_{k,n_\star}|c_{k,n_\star}|^2 \big\|_{L^2} & \lesssim \alpha_k.
\end{align*}
\end{lemma}
\begin{proof}
Using the decomposition $v_k=v_{k,n_\star}+v_{k,\perp}$, we note that
\[
v_k^3 = v_{k,n_\star}^3 + 3 v_{k,n_\star}^2 v_{k,\perp} + 3 v_{k,n_\star} v_{k,\perp}^2 + v_{k,\perp}^3,
\]
with
\[
v_{k,n_\star}^3 = c_{k,n_\star}^3 e^{3 in_\star s} + \overline{c}_{k,n_\star}^3 e^{- 3in_\star s} 
+ 3 c_{k,n_\star} | c_{k,n_\star}|^2 e^{in_\star s} + 3 \overline{c}_{k,n_\star} | c_{k,n_\star}|^2 e^{-in_\star s}.
\]
Thus, for any $n\in \Z\setminus \left\{-3n_\star,-n_\star,n_\star,3n_\star\right\}$,
\begin{align*}
\big\|C_n(v_k^3)\big\|_{L^1} & \lesssim \|v_k^2v_{k,\perp}\|_{L^1_sL^1_y} +\|v_kv_{k,\perp}^2\|_{L^1_sL^1_y}+\|v_{k,\perp}^3\|_{L^1_sL^1_y} \lesssim \|v_k^2v_{k,\perp}\|_{L^1_sL^1_y} +\|v_{k,\perp}^3\|_{L^1_sL^1_y},
\\ 
\big\|C_n(v_k^3) \big\|_{L^2} & \lesssim \|v_k^2v_{k,\perp}\|_{L^2_sL^2_y} +\|v_kv_{k,\perp}^2\|_{L^2_sL^2_y} +\|v_{k,\perp}^3\|_{L^2_sL^2_y}\lesssim \|v_k^2v_{k,\perp}\|_{L^1_sL^1_y} +\|v_{k,\perp}^3\|_{L^1_sL^1_y}.
\end{align*}
Moreover,
\begin{align*}
\big\|C_{n_\star}(v_k^3) - 3c_{k,n_\star}|c_{k,n_\star}|^2 \big\|_{L^1} \lesssim \|v_k^2v_{k,\perp}\|_{L^1_sL^1_y}
+\|v_{k,\perp}^3\|_{L^1_sL^1_y},
\end{align*}
and
\begin{align*}
\big\|C_{n_\star}(v_k^3) - 3c_{k,n_\star}|c_{k,n_\star}|^2 \big\|_{L^2} \lesssim \|v_k^2v_{k,\perp}\|_{L^2_sL^2_y}
+\|v_{k,\perp}^3\|_{L^2_sL^2_y}.
\end{align*}
To finish the proof, we apply Lemma \ref{le:ou}.
\end{proof}

We provide consequences of the above estimates for the source terms $h_{k,n}$ of \eqref{eq:vn}.

\begin{lemma}\label{le:vc} 
For $n\in \Z\setminus\{-2n_\star,0,2n_\star\}$,
\begin{equation*}
\|h_{k,n}\|_{L^1}+\|h_{k,n}\|_{L^2} \lesssim 1
\end{equation*}
and
\begin{equation*}
\|h_{k,0}\|_{L^1}+\|h_{k,0}\|_{L^2}+\|h_{k,2n_\star}\|_{L^1}+\|h_{k,2n_\star}\|_{L^2} \lesssim \alpha_k^{-1}.
\end{equation*}
Moreover,
\begin{align*}
\|h_{k,0}-H_{k,0}\|_{L^1} +
\|h_{k,2n_\star} - H_{k,2n_\star}\|_{L^1} \lesssim \alpha_k,
\end{align*}
where
\begin{align*}
H_{k,0}= 2 a\alpha_k^{-1}|c_{k,n_\star}|^2,\quad 
H_{k,2n_\star}=a \alpha_k^{-1}c_{k,n_\star}^2 + 2a \alpha_k^{-1} \overline{c}_{k,n_\star}c_{k,3n_\star}.
\end{align*}
Last,
\begin{equation*}
\|h_{k,n_\star} - H_{k,n_\star}\|_{L^1}+
\|h_{k,n_\star} - H_{k,n_\star}\|_{L^2} \lesssim \alpha_k
\end{equation*}
where
\begin{equation*}
H_{k,n_\star}= 2 a \alpha_k^{-1} \left( c_{k,0}c_{k,n_\star} + \overline{c}_{k,n_\star}c_{k,2n_\star} \right)
+3bc_{k,n_\star}|c_{k,n_\star}|^2 
\end{equation*}
\end{lemma}

Now, we give consequences for some of the Fourier modes of $v_k$.
The estimates on $\|c_{k,n}\|_{L^\infty}$ below improve the ones already obtained in Remark \ref{rk:pb}.
\begin{lemma}\label{le:aa} 
For any $n\in\Z\setminus \{-2n_\star,-n_\star,0,n_\star,2n_\star\}$,
\begin{equation*}
\|c_{k,n}\|_{L^\infty} \lesssim \frac{\alpha_k}{\sqrt{n^2+1}}.
\end{equation*}
\end{lemma}
\begin{proof}
From Lemma \ref{le:vc}, for all $n\in\Z\setminus \{-2n_\star,0,2n_\star\}$,
\begin{equation*}
\|h_{k,n}\|_{L^1} \lesssim 1.
\end{equation*}
Let $0< n < n_\star$ (if $n_\star>1$). From the proof of Lemma \ref{le:vp}, see estimate \eqref{eq:lb}, we have
$\mu_{k,n}<0$ and 
\begin{equation*}
 \lambda_{k,n} \geq \delta \,\frac{1+n^2}{\alpha_k^2}.
\end{equation*}
Using the fact that $c_{k,n}$ is an $H^1$ solution of \eqref{eq:vn} on $\R$, we have
\begin{equation*}
c_{k,n}(y) =
-\frac 1{2\sqrt{\lambda_{k,n}}} \left(\int_y^{+\infty} e^{-\sqrt{\lambda_{k,n}} (\tau-y)} h_{k,n}(\tau) \ud \tau
+\int_{-\infty}^y e^{\sqrt{\lambda_{k,n}} (\tau-y)} h_{k,n}(\tau) \ud \tau\right).
\end{equation*}
Thus, for any $0< n< n_\star$, for all $y\in \R$,
\begin{equation*}
 |c_{k,n}(y)|^2 \lesssim \frac 1{\lambda_{k,n}} \|h_{k,n}\|_{L^1}^2\lesssim \frac{\alpha_k^2}{1+n^2} .
\end{equation*}
Let $n>n_\star$, $n\neq 2n_\star$. We have $\mu_{k,n}>0$ and 
\begin{equation*}
 - \lambda_{k,n} \geq \delta \,\frac{1+n^2}{\alpha_k^2}.
\end{equation*}
In this case,
\begin{equation*}
c_{k,n}(y) = 
\frac{1}{\sqrt{-\lambda_{k,n}}} \int_{y}^{+\infty} \sin\left(\sqrt{-\lambda_{k,n}} (\tau-y)\right) h_{k,n}(\tau) \ud \tau,
\end{equation*}
and thus, for $n>n_\star$, $n\neq 2n_\star$, for all $y\in \R$,
\begin{equation*}
 |c_{k,n}(y)|^2 \lesssim \frac 1{|\lambda_{k,n}|} \|h_{k,n}\|_{L^1}^2\lesssim \frac{\alpha_k^2}{1+n^2} .
\end{equation*}
Gathering the estimates above, we have proved the lemma.
\end{proof}

\section{Asymptotic behavior of the period}

\begin{lemma}\label{le:bl}
The sequence $(\lambda_{k,n_\star})_k$ is bounded.
In particular, there exists $\lambda\in \R$ such that up to a subsequence
\begin{equation}\label{eq:Tl}
\lim_{k\to+\infty} \lambda_{k,n_\star} =
 \lim_{k\to+\infty} \frac 2{\alpha_k^2} \left(1-\frac{T_\star^2}{T_k^2}\right)=\lambda.
\end{equation}
\end{lemma}
\begin{proof}
We prove that the sequence $(\lambda_{k,n_\star})_k$ is bounded, which is enough to justify the lemma.
From \eqref{eq:vn}, recall the equation of $c_{k,n_\star}$
\begin{equation}\label{eq:vs}
- c_{k,n_\star}'' + \lambda_{k,n_\star} c_{k,n_\star} = h_{k,n_\star}.
\end{equation}
Multiplying \eqref{eq:vs} by $\overline{c}_{k,n_\star}$, integrating and then integrating by parts, we obtain
\begin{equation*}
 \lambda_{k,n_\star} \|c_{k,n_\star}\|_{L^2}^2 = - \|c_{k,n_\star}'\|_{L^2}^2 - \int h_{k,n_\star} \overline{c}_{k,n_\star}.
\end{equation*}
Since, for any $y\in\R$, $|c_{k,n_\star}(y)|^2 \gtrsim \int_0^{2\pi} |v_{k,n_\star}(s,y)|^2 ds$, we have
from Lemma \ref{le:im},
\[
\|c_{k,n_\star}\|_{L^2} \gtrsim \|v_{k,n_\star}\|_{L^2_sL^2_y} \gtrsim 1.
\]
Thus, we obtain
\begin{equation*}
 |\lambda_{k,n_\star}| \lesssim 
 \|c_{k,n_\star}'\|_{L^2}^2 + 
 \| c_{k,n_\star}\|_{L^2}\| h_{k,n_\star} \|_{L^2}.
\end{equation*}
By the Parseval identity,
\begin{equation*}
\|c_{k,n_\star}'\|_{L^2}^2 \lesssim \|\partial_y v_k\|_{L^2_sL^2_y}^2 \lesssim 1,\quad
\|c_{k,n_\star}\|_{L^2}^2 \lesssim \| v_k\|_{L^2_sL^2_y}^2 \lesssim 1.
\end{equation*}
Using also Lemma \ref{le:vc} for $n=n_\star$ (note that $n_\star\geq 1$), we have proved $|\lambda_{k,n_\star}|\lesssim 1$.
\end{proof}

\begin{remark}
    In the case $n_\star=1$, it follows from \cite{coron} that $\lambda\geq 0$ without the need of hypothesis (H3). Stronger inequality $\lambda>0$ needs this hypothesis, 
    see Proposition \ref{pr:dc}. 
\end{remark}

\section{Main order of two Fourier modes}

\begin{lemma}\label{le:ww}
It holds
\begin{align}
\lim_{k\to +\infty}\alpha_k^{-1}\|c_{k,0} - a\alpha_k|c_{k,n_\star}|^2\|_{L^\infty}&=0,\label{eq:w1}\\
\lim_{k\to+\infty} \alpha_k^{-1}\|c_{k,2n_\star} + \tfrac a6 \alpha_k c_{k,n_\star}^2 \|_{L^\infty}
&= 0.\label{eq:w2}
\end{align}
\end{lemma}
\begin{proof}
We start with $c_{k,0}$ which satisfies the equation (see \eqref{eq:vn})
\begin{equation}\label{eq:v0}
- c_{k,0}'' + \lambda_{k,0} c_{k,0} = h_{k,0},
\end{equation}
where from \eqref{eq:ml}, $\lambda_{k,0}=2\alpha_k^{-2}$.
Solving this equation, we obtain
\begin{equation*}
c_{k,0}(y) = 
\frac1{2\sqrt{\lambda_{k,0}}} \left(\int_y^{+\infty} e^{-\sqrt{\lambda_{k,0}}(\tau-y)}h_{k,0}(\tau) \ud \tau
+ \int_{-\infty}^y e^{\sqrt{\lambda_{k,0}}(\tau-y)}h_{k,0}(\tau) \ud \tau\right).
\end{equation*}
Moreover, the function $H_{k,0}$ being defined in Lemma \ref{le:vc}, we set
\begin{equation*}
A_{k,0}(y) = 
\frac1{2\sqrt{\lambda_{k,0}}} \left(\int_y^{+\infty} e^{-\sqrt{\lambda_{k,0}}(\tau-y)}H_{k,0}(\tau) \ud \tau
+ \int_{-\infty}^y e^{\sqrt{\lambda_{k,0}}(\tau-y)}H_{k,0}(\tau) \ud \tau\right).
\end{equation*}
Thus, using $\lambda_{k,0}=2\alpha_k^{-2}$ and then Lemma \ref{le:vc}, we obtain
\begin{equation*}
\|c_{k,0}-A_{k,0}\|_{L^\infty}
 \lesssim \alpha_k \|h_{k,0}-H_{k,0}\|_{L^1} \lesssim \alpha_k^2 .
\end{equation*}
Now, we integrate by parts twice the two integrals in the above expression of $A_{k,0}$
\begin{equation*}
A_{k,0}(y) = 
\frac{H_{k,0}(y)}{\lambda_{k,0}}
+ \frac1{2\lambda_{k,0}^\frac32} \left(\int_y^{+\infty} e^{-\sqrt{\lambda_{k,0}}(\tau-y)}H_{k,0}''(\tau) \ud \tau
+ \int_{-\infty}^y e^{\sqrt{\lambda_{k,0}}(\tau-y)}H_{k,0}''(\tau) \ud \tau\right).
\end{equation*}
Observe that
\[
H_{k,0}'' = 2 a\alpha_k^{-1}|c_{k,n_\star}^2|''
=4 a\alpha_k^{-1}\left(|c_{k,n_\star}'|^2+\Re(\overline{c}_{k,n_\star}''c_{k,n_\star})\right).
\]
Thus, using \eqref{eq:vs} to replace $c_{k,n_\star}''$, and recalling that
$|\lambda_{k,n_\star}|\lesssim 1$, we obtain
\[
|H_{k,0}''| \lesssim \alpha_{k}^{-1} \left( (c_{k,n_\star}')^2+c_{k,n_\star}^2+|c_{k,n_\star}||h_{k,n_\star}|\right),
\]
so that $\|H_{k,0}''\|_{L^1}\lesssim \alpha_k^{-1}$ by \eqref{eq:p4} and Lemma \ref{le:vc}.
It follows from $\lambda_{k,0}=2\alpha_k^{-2}$ that
\[
\|A_{k,0} - \tfrac12 \alpha_k^2H_{k,0}\|_{L^\infty}
\lesssim \alpha_k^3 \|H_{k,0}''\|_{L^1} \lesssim \alpha_k^2,
\]
and thus
\[
\|c_{k,0} - \tfrac12\alpha_k^2H_{k,0}\|_{L^\infty}\lesssim 
\|c_{k,0} - A_{k,0}\|_{L^\infty} + \|A_{k,0} - \tfrac12\alpha_k^2H_{k,0}\|_{L^\infty}
\lesssim \alpha_k^2.
\]
Therefore, we have proved \eqref{eq:w1}.

Second, we prove similar estimates for $c_{k,2n_\star}$ which satisfies the equation
\begin{equation*}
- c_{k,2n_\star}'' + \lambda_{k,2n_\star} c_{k,2n_\star} = h_{k,2n_\star}
\end{equation*}
with $\lambda_{k,2n_\star}=2\alpha_{k}^{-2}\left(1-4T_\star^2/T_k^2\right)
\sim-6\alpha_k^{-2}$ as $k\to+\infty$.
The starting point is the formula
\[
c_{k,2n_\star}(y) = \frac1{\sqrt{-\lambda_{k,2n_\star}}}
\int_{y}^{+\infty} \sin\left(\sqrt{-\lambda_{k,2n_\star}}(\tau-y)\right)h_{k,2n_\star}(\tau) \ud \tau,
\]
and we set, $H_{k,2n_\star}$ being defined in Lemma \ref{le:vc},
\[
A_{k,2n_\star}(y) = \frac1{\sqrt{-\lambda_{k,2n_\star}}}
\int_{y}^{+\infty} \sin\left(\sqrt{-\lambda_{k,2n_\star}}(\tau-y)\right)H_{k,2n_\star}(\tau) \ud \tau.
\]
Thus, using Lemma \ref{le:vc} and $\lim_{k\to +\infty} \alpha_k^2\lambda_{k,2n_\star}=-6$, we obtain
\[
\|c_{k,2n_\star}-A_{k,2n_\star}\|_{L^\infty}
\lesssim \alpha_k \|h_{k,2n_\star}-H_{k,2n_\star}\|_{L^1} \lesssim \alpha_k^2.
\]
We split the source term $H_{k,2n_\star}$ into two pieces and the function $A_{k,2n_\star}$ accordingly
\[
H_{k,2n_\star} = H_{k,2n_\star}^\sharp + H_{k,2n_\star}^\flat,\quad
A_{k,2n_\star} = A_{k,2n_\star}^\sharp + A_{k,2n_\star}^\flat,
\]
where (see Lemmma \ref{le:vc})
\[
H_{k,2n_\star}^\sharp = a\alpha_k^{-1}c_{k,n_\star}^2 ,\quad
H_{k,2n_\star}^\flat= 2a \alpha_k^{-1} \overline{c}_{k,n_\star}c_{k,3n_\star}.
\]
After two integration by parts,
\begin{equation*}
A_{k,2n_\star}^\sharp(y) = 
\frac{H_{k,2n_\star}^\sharp(y)}{\lambda_{k,2n_\star}}
- \frac1{ (-\lambda_{k,2n_\star})^\frac32} \int_y^{+\infty} \sin\left(\sqrt{-\lambda_{k,2n_\star}}(\tau-y)\right) (H_{k,2n_\star}^\sharp)''(\tau) \ud \tau.
\end{equation*}
Observe that
\begin{equation*}
(H_{k,2n_\star}^\sharp)''= a \alpha_k^{-1} (c_{k,n_\star}^2)''
= 2 a \alpha_k^{-1} \big(c_{k,n_\star}''c_{k,n_\star}+(c_{k,n_\star}')^2\big).
\end{equation*}
Thus, using \eqref{eq:vs} to replace $c_{k,n_\star}''$ and recalling that
$|\lambda_{k,n_\star}|\lesssim 1$, we obtain
\[
|(H_{k,2n_\star}^\sharp)''| \lesssim \alpha_{k}^{-1} \left( |c_{k,n_\star}'|^2+|c_{k,n_\star}|^2+|c_{k,n_\star}||h_{k,n_\star}|\right)
\]
so that $\|(H_{k,2n_\star}^\sharp)''\|_{L^1}\lesssim \alpha_k^{-1}$, and thus
$\|A_{k,2n_\star}^\sharp - \lambda_{k,2n_\star}^{-1}H_{k,2n_\star}^\sharp\|_{L^\infty}
\lesssim \alpha_k^2$.

For $A_{k,2n_\star}^\flat$, we have to rely on the equation of $c_{k,3 n_\star}$.
We have two expressions for $A_{k,2n_\star}^\flat$
\begin{align}
\label{eq:t1}
A_{k,2n_\star}^\flat(y) & = \frac1{\sqrt{-\lambda_{k,2n_\star}}}
\int_{y}^{+\infty} \sin\left(\sqrt{-\lambda_{k,2n_\star}}(\tau-y)\right)H_{k,2n_\star}^\flat(\tau) \ud \tau,\\
\label{eq:t2}
A_{k,2n_\star}^\flat(y) & = \frac{H_{k,2n_\star}^\flat(y)}{\lambda_{k,2n_\star}}
- \frac1{ (-\lambda_{k,2n_\star})^\frac32} \int_y^{+\infty} \sin\left(\sqrt{-\lambda_{k,2n_\star}}(\tau-y)\right) (H_{k,2n_\star}^\flat)''(\tau) \ud \tau.
\end{align}
Observe that
\begin{align*}
H_{k,2n_\star}^\flat& =2a \alpha_k^{-1} \overline{c}_{k,n_\star}c_{k,3n_\star},\\
(H_{k,2n_\star}^\flat)''
&=2a\alpha_k^{-1} (\overline{c}_{k,n_\star}c_{k,3n_\star})''\\
&=2a\alpha_k^{-1} (\overline{c}_{k,n_\star}''c_{k,3n_\star}+\overline{c}_{k,n_\star}'c_{k,3n_\star}'+\overline{c}_{k,n_\star}c_{k,3n_\star}'').
\end{align*}
Note that expression \eqref{eq:t2} is not sufficient by itself to estimate $A_{k,2n_\star}^\flat$ as was done for $A_{k,0}$.
Indeed, using the equation of $c_{k,3n_\star}$, the term $c_{k,3n_\star}''$ will provide a term
$\alpha_k^{-2} c_{k,3n_\star}$ which is too large for our needs.
The idea is to combine the two expressions \eqref{eq:t1}, \eqref{eq:t2} to involve the equation of $c_{k,3n_\star}$.
Indeed,
\begin{align}
({\lambda_{k,2n_\star}}-{\lambda_{k,3n_\star}}) A_{k,2n_\star}^\flat 
&= {\lambda_{k,2n_\star}} \mbox{\eqref{eq:t2}} - {\lambda_{k,3n_\star}} \mbox{\eqref{eq:t1}}
\nonumber \\
&= H_{k,2n_\star}^\flat(y)
+ \frac{2a\alpha_k^{-1}}{ (-\lambda_{k,2n_\star})^\frac12 } \int_y^{+\infty} \sin\left(\sqrt{-\lambda_{k,2n_\star}}(\tau-y)\right) S(\tau) \ud \tau, \label{eq:sa}
\end{align}
where
\[
S= - (\overline{c}_{k,n_\star}c_{k,3n_\star})'' + \lambda_{k,3n_\star} \overline{c}_{k,n_\star}c_{k,3n_\star}.
\]
Our objective is to prove that $\|A_{k,2n_\star}^\flat\|_{L^\infty} \lesssim \alpha_k^2$.
Since $|{\lambda_{k,2n_\star}}-{\lambda_{k,3n_\star}}|\gtrsim \alpha_k^{-2}$, it is enough to prove that $\eqref{eq:sa}$
is uniformly bounded in $y$ and $k$.
Using \eqref{eq:p3} and Lemma \ref{le:aa}, the first term in \eqref{eq:sa} satisfies $\|H_{k,2n_\star}^\flat\|_{L^\infty} \lesssim 1$.
For the second term, we see that the multiplicative factor $\alpha_k^{-1}/(-\lambda_{k,2n_\star})^{\frac12}$ is bounded
and thus it is sufficient to prove that $\|S\|_{L^1}\lesssim 1$.
To do so, we decompose $S=S_1+S_2+S_2$, where
\begin{align*}
S_1 & = - c_{k,n_\star}''c_{k,3n_\star}, \\
S_2 & = - c_{k,n_\star}(c_{k,3n_\star}''- \lambda_{k,3n_\star} c_{k,3n_\star}),\\
S_3 & = - c_{k,n_\star}'c_{k,3n_\star}' .
\end{align*}
Using the equation \eqref{eq:vs} of $c_{k,n_\star}$ and Lemma \ref{le:aa}, we find
$\|S_1\|_{L^1} \lesssim \alpha_k$.
The equation of $c_{k,3n_\star}$ gives $S_2 = c_{k,n_\star}h_{k,3n_\star}$
and by Lemma~\ref{le:vc}, we have $\|h_{k,3n_\star}\|_{L^2} \lesssim 1$.
Thus, $\|S_2\|_{L^1} \lesssim 1$.
For the term $S_3$, we use \eqref{eq:p1} which proves that $\|S_3\|_{L^1}\lesssim 1$.

It follows from the previous estimates that
\[
\|c_{k,2n_\star}-\lambda_{k,2n_\star}^{-1}H_{k,2n_\star}^\sharp\|_{L^\infty}
\lesssim \alpha_k^2.
\]
Thus, using also $\lim_{k\to +\infty} \alpha_k^2\lambda_{k,2n_\star}=-6$, we have proved \eqref{eq:w2}.
\end{proof}

\begin{lemma}\label{le:6}
It holds
\begin{equation*}
 \lim_{k\to +\infty} \left\| h_{k,n_\star} - 4 \sigma c_{k,n_\star}|c_{k,n_\star}|^2\right\|_{L^2} = 0.
\end{equation*}
\end{lemma}
\begin{proof}
From Lemma \ref{le:vc}, one has $\|h_{k,n_\star} - H_{k,n_\star}\|_{L^2}  \lesssim \alpha_k$,
where
\[
H_{k,n_\star}= 2 a \alpha_k^{-1}  c_{k,0}c_{k,n_\star} + 2 a \alpha_k^{-1}  \overline{c}_{k,n_\star}c_{k,2n_\star} 
+3bc_{k,n_\star}|c_{k,n_\star}|^2 .
\]
Moreover, from  Lemma \ref{le:ww},
\[
\lim_{k\to +\infty} \|2a\alpha_k^{-1}c_{k,0}c_{k,n_\star} - 2a^2 |c_{k,n_\star}|^2 c_{k,n_\star} \|_{L^2} =0,
\]
and
\[
\lim_{k\to +\infty} \| 2a\alpha_k^{-1} {\overline{c}}_{k,n_\star} c_{k,2n_\star} + \tfrac 13 a^2|c_{k,n_\star}|^2 c_{k,n_\star}\|_{L^2} =0.
\]
Setting $\sigma = \frac5{12} a^2 + \frac 34 b$
as in formula \eqref{eq:si}, we obtain the desired estimate.
\end{proof}

\section{Lower bound in supremum norm}

\begin{lemma}\label{le:li}
Up to a subsequence,
\[
\|v_{k,\star}\|_{L^\infty_sL^\infty_y}\gtrsim 1. 
\]
\end{lemma}
\begin{proof}
From Lemma \ref{le:bv}, we know that $\|v_k\|_{L^\infty_sL^\infty_y} \gtrsim 1$ (we tacitly extract a subsequence when needed) and thus we only need to prove that $\lim_{k\to\infty} \|v_{k,\perp}\|_{L^\infty_sL^\infty_y}=0$.

First, we recall that
\begin{equation}\label{eq:li}
\mbox{for any $n\in \zperp$,}\quad 
\|c_{k,n}\|_{L^\infty} \lesssim \frac{\alpha_k}{\sqrt{n^2+1}}.
\end{equation}
Indeed, \eqref{eq:li} is proved for all $n\in\Z\setminus \{-2n_\star,-n_\star,0,n_\star,2n_\star\}$ in Lemma \ref{le:aa},
and for $n=0$ and $n=\pm2n_\star$, it is a consequence of Lemma \ref{le:ww}.

Combining \eqref{eq:li} and \eqref{eq:l2}, for any $n\in \zperp$, we obtain
\begin{equation*}
\|c_{k,n}\|_{L^4} \lesssim \|c_{k,n}\|_{L^2}^\frac12\|c_{k,n}\|_{L^\infty}^\frac12
\lesssim \frac{\alpha_k}{\sqrt{1+n^2}} \left( \|c_{k,n}'\|_{L^2} + \alpha_k \|h_{k,n}\|_{L^2}\right)^\frac12.
\end{equation*}
Thus,
\begin{equation*}
\|c_{k,n}\|_{L^4} 
\lesssim \alpha_k \left(\frac1{(1+n^2)^\frac23} + \|c_{k,n}'\|_{L^2}^2 + \alpha_k^2\|h_{k,n}\|_{L^2}^2\right).
\end{equation*}
Summing in $n\in \zperp$, using the Parseval identity and $\alpha_k \|q_k\|_{L^2_sL^2_y}\lesssim1$, we obtain
\[
\sum_{n\in\zperp} \|c_{k,n}\|_{L^4} \lesssim 
\alpha_k \left( 1 + \|\partial_y v_k\|_{L^2_sL^2_y}^2 + \alpha_k^2 \|q_k\|_{L^2_sL^2_y}^2 \right) \lesssim \alpha_k.
\]
By the triangle inequality, for all $s\in [0,2\pi]$,
\[
\|v_{k,\perp} (s)\|_{L^4} \lesssim \sum_{n\in\zperp} \|c_{k,n}\|_{L^4} \lesssim \alpha_k,
\]
which means exactly that $\| v_{k,\perp}\|_{L^\infty_sL^4_y} \lesssim \alpha_k$.

We finish the proof by using a Sobolev estimate in the $y$ variable
\[
\|v_{k,\perp}\|_{L^\infty_sL^\infty_y} \lesssim \|v_{k,\perp}\|_{L^\infty_sL^4_y}^\frac23\|\partial_y v_{k,\perp}\|_{L^\infty_sL^2_y}^\frac13 \lesssim \alpha_k^\frac13
\]
using $\|\partial_y v_{k,\perp}\|_{L^\infty_sL^2_y}\lesssim \|\partial_y v_k\|_{L^\infty_sL^2_y}+\|\partial_y v_{k,\star}\|_{L^\infty_sL^2_y}\lesssim \alpha_k^{-1}$
from Lemma \ref{le:bv} and \eqref{eq:p3}.
\end{proof}
\begin{remark}\label{rk:am}
Note that Lemma \ref{le:li} allows us to weaken hypothesis (H3) compared to the corresponding hypothesis in \cite{KM26}.
\end{remark}

\section{Convergence of the dominant component}

We recall a standard compactness result (see \cite[Proposition 1]{KM26} and also \cite{BeCe, lions}).
\begin{proposition}[\cite{KM26}]\label{pr:dc}
Let $\lambda\in \R$ and $\sigma\in \R$.
If there exists a sequence $((a_k,b_k))_k$ of $H^2(\R)\times H^2(\R)$ functions 
which is bounded in $H^1$, such that
\begin{equation}\label{eq:ab}
\lim_{k\to+\infty} \left\{\Bigl\|a_k''-\lambda a_k + \sigma a_k(a_k^2+b_k^2) \Bigr\|_{L^2} 
+ \Bigl\| b_k''-\lambda b_k + \sigma b_k(a_k^2+b_k^2) \Bigr\|_{L^2}\right\} 
= 0
\end{equation}
and
\[
\liminf_{k\to+\infty} \left(\|a_k\|_{L^\infty}+ \|b_k\|_{L^\infty}\right) \gtrsim 1,
\]
then $\lambda>0$ and $\sigma>0$. Moreover, 
there exists an integer $J\geq 1$ and for all $j\in \{1,\ldots, J\}$,
there exist $\theta_j\in [-1,1]$ and a sequence of
reals $(r_{j,k})_k$, such that
\begin{equation*}
\lim_{k\to+\infty} \left\{\|a_k - W_k\|_{H^1}+\| b_k - Z_k\|_{H^1} \right\}=0
\end{equation*}
where
\begin{equation}\label{eq:Wk}
W_k(y)=\sum_{j=1}^J \cos(\theta_j) \sqrt{\lambda} Q\bigl(\sqrt{\lambda} (y-r_{j,k})\bigr),
\quad
Z_k(y)=\sum_{j=1}^J \sin(\theta_j) \sqrt{\lambda} Q\bigl(\sqrt{\lambda} (y-r_{j,k})\bigr)
\end{equation}
and, if $J\geq 2$, for any $i,j\in \{1,\ldots,J\}$, $i\neq j$,
\begin{equation}\label{eq:rj}
\lim_{k\to +\infty} |r_{i,k}-r_{j,k}|=+\infty.
\end{equation}
\end{proposition}

Set
\[
c_{k,n_\star} = \frac 12 ( a_{k,n_\star} + ib_{k,n_\star}), \quad a_{k,n_\star},b_{k,n_\star}\in \R.
\]
From \eqref{eq:vs}, Lemma \ref{le:6} and the convergence $\lim_{k\to+\infty} \lambda_{k,n_*} = \lambda$, we have
\begin{align*}
 \lim_{k\to+\infty} \left\|a_{k,n_\star}''-\lambda a_{k,n_\star} + \sigma a_{k,n_\star}
 (a_{k,n_\star}^2+b_{k,n_\star}^2) \right\|_{L^2} &= 0,\\
 \lim_{k\to+\infty} \left\|b_{k,n_\star}''-\lambda b_{k,n_\star} + \sigma b_{k,n_\star}
 (a_{k,n_\star}^2+b_{k,n_\star}^2) \right\|_{L^2} &= 0.
 \end{align*}
Moreover, by Lemma \ref{le:bv} and Lemma \ref{le:li}, we have
\begin{equation*}
 \|a_{k,n_\star}\|_{H^1}+\|b_{k,n_\star}\|_{H^1} \lesssim 1 \quad\mbox{and}\quad 
 \|a_{k,n_\star}\|_{L^\infty}+\|b_{k,n_\star}\|_{L^\infty} \gtrsim 1.
\end{equation*}
Applying Proposition \ref{pr:dc} to the sequence of coefficients corresponding to the dominant modes $((a_{k,n_\star},b_{k,n_\star}))_k$,
we deduce that $\sigma>0$, $\lambda>0$ and that there exists
an integer $J\geq 1$ and for all $j\in \{1,\ldots, J\}$,
there exist $\theta_j\in [0,2\pi)$ and a sequence of
reals $(r_{j,k})_k$ such that
\begin{equation}\label{eq:zz}
\lim_{k\to+\infty} \left\{\|a_{k,n_\star} - W_k\|_{H^1}+\| b_{k,n_\star} - Z_k\|_{H^1} \right\}=0
\end{equation}
where $(W_k)_k$, $(Z_k)_k$ and $(r_{j,k})_k$ are as in \eqref{eq:Wk} and \eqref{eq:rj}.
Note that $\sigma>0$ proves Theorem \ref{thm:2} by contradiction.

Now, we finish the proof of Theorem \ref{thm:1}.
We introduce the notation 
\[
\omega_k = \frac{T_\star}{T_k}=\frac{\sqrt{2}\pi n_\star}{T_k}.
\]
By \eqref{eq:Tl} and $\lambda>0$, $\lim_{k\to +\infty} \omega_k=1$
and
\[
\lim_{k\to+\infty} \frac{1-\omega_k^2}{\alpha_k^2} = \lambda.
\]
In particular
\[
1-\omega_k = \frac{\lambda}{1+\omega_k} \alpha_k^2+ o(\alpha_k^2)
\quad \mbox{and so}\quad
\frac{T_k}{\sqrt{2}\pi n_\star} = \frac1{\omega_k}
=1+\frac{\lambda }2\alpha_k^2+o(\alpha_k^2).
\]
 
We go back to the original variables
\[
\eta_k(t,x)=\alpha_k v_k\left(\frac{2\pi}{T_k} t,\alpha_k x\right)
\]
where from Lemma \ref{le:im}, we have the decomposition
$v_k = v_{k,\star}+v_{k,\perp}$ with
\[
v_{k,\star}(s,y)=a_{k,n_\star}(y) \cos(n_\star s) + b_{k,n_\star}(y) \sin(n_\star s) ,\quad
\|v_{k,\perp}\|_{L^\infty_sL^2_y} \lesssim \alpha_k.
\]
We observe that
\begin{align*}
& \eta_k(t,x)-\alpha_k \left( W_k(\alpha_k x) \cos(\omega_k t)+ Z_k(\alpha_k x) \sin(\omega_k t)\right)\\
&\quad = \alpha_k \left( (a_{k,n_\star}-W_k)(\alpha_k x) \cos(\omega_k t)
+(b_{k,n_\star}-Z_k)(\alpha_k x) \sin(\omega_k t)
+ v_{k,\perp}\left(\frac {2\pi}{T_k} t,\alpha_k x\right)\right)
\end{align*}
and thus, for all $t\in [0,T]$,
\begin{align*}
&\alpha_k^{-1}\int \left|\eta_k(t,x)-\alpha_k \left(W_k(\alpha_k x) \cos(\omega_k t)+Z_k(\alpha_k x) \sin(\omega_k t)\right)\right|^2 \ud x \\
&\quad \lesssim \|a_{k,n_\star}-W_k\|_{L^2}^2
+\|b_{k,n_\star}-Z_k\|_{L^2}^2 + \|v_{k,\perp}\|_{L^\infty_sL^2_y}^2.
\end{align*}
Using \eqref{eq:zz} and $\|v_{k,\perp}\|_{L^\infty_sL^2_y} \lesssim \alpha_k$, this implies that
\[
\lim_{k\to+\infty} \alpha_k^{-1} \sup_{t\in\R}
\int \left|\eta_k(t,x)-\alpha_k \left(W_k(\alpha_k x) \cos(\omega_k t)+ Z_k(\alpha_k x) \sin(\omega_k t)\right)\right|^2 \ud x =0.
\]
Using $\cos(\theta_j)\cos(\omega_k t) + \sin(\theta_k)\sin(\omega_k t)
=\cos(\omega_k t - \theta_j)$, we have
\[
W_k(\alpha_k x) \cos(\omega_k t)+Z_k(\alpha_k x) \sin(\omega_k t)
= \sum_{j=1}^J \sqrt{\lambda} Q\left(\sqrt{\lambda} (\alpha_k x-r_{j,k})\right) \cos(\omega_k t - \theta_j).
\]
Defining
\[
\varepsilon_k = \sqrt{1-\omega_k^2} >0
\]
so that $\lim_{k\to+\infty} \frac{\varepsilon_k}{\alpha_k} = \sqrt{\lambda}$,
we have proved (ii) of Theorem \ref{thm:1} (recall that (i) was proved in Lemma \ref{le:vp}).

\section*{Statement}

No AI tools were used for the conception and the redaction of this article, which is seen by the authors as a natural extension of their previous work \cite{KM26}.

\end{document}